\documentclass[12pt, a4paper, dvipdfmx]{article}
\usepackage{comment}
\usepackage{float}
\usepackage{color}
\usepackage{enumitem}
\usepackage{multicol}
\usepackage{multirow}
\usepackage{wrapfig}
\usepackage{comment}
\usepackage{dotseqn}
\usepackage{graphicx}
\usepackage{bm}
\usepackage{url}
\usepackage{underscore}
\usepackage{colortbl}
\usepackage{tabularx}
\usepackage{fancyhdr}
\usepackage{ulem}
\usepackage{cite}
\usepackage{amsmath,amssymb,amsfonts,amsthm}
\usepackage{wasysym}
\usepackage{mathtools}
\usepackage{mathrsfs}
\usepackage{setspace}
\usepackage{algorithmic}
\usepackage{tikz}
\usetikzlibrary{arrows.meta}
\usepackage{textcomp}

\theoremstyle{definition}
\newtheorem{df}{\textbf{Definition}}[section]
\newtheorem{thm}[df]{\textbf{Theorem}}
\newtheorem{pr}[df]{\textbf{Proposition}}
\newtheorem{lem}[df]{\textbf{Lemma}}

\newtheorem{eg}[df]{\textbf{Example}}
\newtheorem{re}[df]{\textbf{Remark}}

\DeclareMathOperator{\Hom}{Hom}
\DeclareMathOperator{\Aut}{Aut}

\DeclareMathOperator{\Ind}{Ind}

\DeclareMathOperator{\Res}{Res}
\DeclareMathOperator{\Tr}{Tr}
\DeclareMathOperator{\Sc}{Sc}

\DeclareMathOperator{\mo}{mod}
\DeclareMathOperator{\SL}{SL}

\DeclareMathOperator{\PGL}{PGL}
\DeclareMathOperator{\stmo}{\underline{mod}}
\DeclareMathOperator{\stHom}{\underline{Hom}}

\usepackage[top=30truemm,bottom=30truemm,right=20truemm,left=20truemm]{geometry}

\title{Lifting stable equivalences of Morita type via central $p$-extensions}
\author{Yu Kuzuhara} 
\date{}

\AtEndDocument{%
  \par
  \medskip
  \begin{tabular}{@{}l@{}}%
    Yu Kuzuhara\\
    \textsc{Department of Mathematics, Graduate School of Science,}\\ 
    \textsc{Tokyo University of Science}\\
    1-3, Kagurazaka, Shinjuku-ku, Tokyo, 162-8601, Japan.\\
    \textit{E-mail address}: \texttt{1126702@ed.tus.ac.jp}
  \end{tabular}
  }

\begin{document}
\maketitle
\begin{abstract}
  Let $G$ and $H$ be finite groups with a common Sylow $p$-subgroup $P$ and a common central $p$-subgroup $Z$, 
  where $p$ is a prime. 
  Assume that $G$ and $H$ have the same fusion system on $P$. 
  We establish a stable analogue of a result of S.~Koshitani, C.~Lassueur and B.~Sambale 
  concerning central extensions of Morita equivalences induced by Scott modules. 
  Without assuming the Brauer indecomposability of the relevant Scott module, 
  we prove that this Scott module induces a relatively $Z$-stable equivalence of Morita type between the principal blocks of $G$ and $H$ if and only if 
  the corresponding Scott module induces a stable equivalence of Morita type between the principal blocks of $G/Z$ and $H/Z$. 
  As an application, 
  we consider finite groups having a common generalized quaternion Sylow $2$-subgroup. 
  We prove that, 
  if two such finite groups have the same fusion system on their common Sylow $2$-subgroup, 
  then the corresponding Scott module is Brauer indecomposable. 
\end{abstract}
\section{Introduction}
In the modular representation theory of finite groups, 
there is an underlying philosophy that the structure of a block is controlled by the isomorphism type of its defect groups. 
Brou\'{e}'s abelian defect group conjecture, 
which describes the correspondence between global and local representations, 
is a representative conjecture reflecting this philosophy. 
From this point of view, 
it is natural to fix a finite $p$-group and investigate blocks having this group as a defect group. 
\par 
L.~Puig introduced the notion of splendid Morita equivalence, 
which is a Morita equivalence induced by a 
$p$-permutation bimodule and its dual, 
and conjectured that there are only finitely many splendid Morita equivalence classes of blocks with a given finite $p$-group as a defect group. 
A standard approach to constructing a splendid Morita equivalence is first to construct a splendid stable equivalence of Morita type via Brou\'{e}'s method (see \cite[Theorem 3.1]{Lin01}). 
One then applies Linckelmann's theorem (see \cite[Theorem 4.14.10]{Lin18}) to show that the resulting stable equivalence is in fact a Morita equivalence. 
\par
A derived equivalence induces a stable equivalence of Morita type. 
Thus, 
stable equivalences of Morita type arise naturally not only in the construction of Morita equivalences, 
but also in the study of derived equivalences between blocks. 
However, 
the presence of a common non-trivial central $p$-subgroup creates a difficulty. 
\par
More precisely, 
let $k$ be an algebraically closed field of characteristic $p > 0$, 
and let $G$ and $H$ be finite groups with a common Sylow $p$-subgroup $P$. 
Suppose that $G$ and $H$ have a common non-trivial central $p$-subgroup $Z$. 
In this setting, 
a splendid stable equivalence of Morita type between the principal blocks of $kG$ and $kH$ is already a splendid Morita equivalence (see~\cite[Proposition 4.2]{Lin01}). 
Therefore, 
an equivalence weaker than a stable equivalence of Morita type is needed in this setting. 
\par
This naturally leads us to consider relatively $Z$-stable equivalences of Morita type. 
Such equivalences are special cases of the more general equivalences introduced by L.~Wang and J. P.~Zhang~\cite{WZ}. 
Subsequently, 
N.~Kunugi and K.~Suzuki~\cite{KN} developed relative versions of Brou\'e's method~\cite[Theorem 1.1]{KN} and Linckelmann's theorem~\cite[Theorem 1.2(iii)]{KN} for relatively $Z$-stable equivalences of Morita type. 
Their results provide a method for first constructing a relatively $Z$-stable equivalence of Morita type from suitable local Morita equivalences and then determining when the resulting relative equivalence is a Morita equivalence between the principal blocks. 
\par
In this paper, 
we consider relatively $Z$-stable equivalences of Morita type arising from central $p$-extensions. 
S.~Koshitani, C.~Lassueur and B.~Sambale~\cite{klb,kls} proved that, 
under suitable assumptions, 
a Morita equivalence between the principal blocks of quotient groups can be lifted to a Morita equivalence between the principal blocks of the corresponding central extensions. 
\par
However, 
the principal blocks of the quotient groups may be stably equivalent of Morita type without being Morita equivalent. 
It is therefore natural to ask whether a stable equivalence of Morita type can be lifted to a relatively $Z$-stable equivalence of Morita type between the principal blocks of the corresponding central extensions. 
\par
Our first main result gives an affirmative answer under the assumption that the two groups have the same fusion system on their common Sylow $p$-subgroup. 
Theorem~\ref{main1}, 
stated below, 
may be viewed as an analogue, 
for stable equivalences of Morita type, 
of the central-extension result in~\cite[Proposition 3.3(b)]{klb}; 
see also~\cite[Theorem A.2]{kls}. 
More precisely, 
we prove the following theorem. 
We use the notation introduced in Section 2. 
\begin{thm} \label{main1}
Let $k$ be an algebraically closed field of characteristic $p > 0$. 
Let $G$ and $H$ be finite groups with a common Sylow $p$-subgroup $P$ 
such that $G$ and $H$ have the same fusion system on $P$, 
and assume that $Z$ is a subgroup of $P$ such that $Z$ is contained in $Z(G) \cap Z(H)$. 
Write $\overline{G} := G/Z, \overline{H} := H/Z$ and $\overline{P} := P/Z$. 
Let $M := \Sc(G\times H, \Delta P)$ and 
$\mathfrak{M} := \Sc(\overline{G} \times \overline{H}, \Delta \overline{P})$ be the Scott $k(G \times H)$-module with respect to $\Delta P$, 
the Scott $k(\overline{G} \times \overline{H})$-module with respect to $\Delta \overline{P}$, respectively. 
Then the following assertions are equivalent. 
\begin{enumerate}[label = (\roman*)]
  \item The pair $(M, M^*)$ induces a relatively $Z$-stable equivalence of Morita type 
  between the principal blocks of $kG$ and $kH$. 
  \item The pair $(\mathfrak{M}, \mathfrak{M}^*)$ induces a stable equivalence of Morita type 
  between the principal blocks of $k\overline{G}$ and $k\overline{H}$.  
\end{enumerate}
\end{thm}
The assumption that the two groups have the same fusion system on their common Sylow $p$-subgroup 
is natural in the present setting (see Remark~\ref{fusion remark}). 
\par
We next apply Theorem~\ref{main1} to finite groups with generalized quaternion Sylow $2$-subgroups. 
If $P \cong Q_{2^n}$, 
where $n \geq 3$, 
then $P/Z(P) \cong D_{2^{n-1}}$, 
where $Q_{2^n}$ denotes the generalized quaternion group of order $2^n$ and 
$D_{2^{n-1}}$ denotes the dihedral group of order $2^{n-1}$. 
Stable equivalences of Morita type induced by Scott modules are well understood for principal blocks with dihedral or Klein four defect groups (see~\cite{kla} and~\cite{CEL}). 
Using these classification results together with Theorem~\ref{main1} and several reduction arguments, 
we obtain the following result. 
Notice that the conclusion does not require $Z(P)$ to be central in either group. 
\begin{thm} \label{main2}
  Let $k$ be an algebraically closed field of characteristic $2$. 
  Let $G$ and $H$ be finite groups with a common generalized quaternion Sylow $2$-subgroup $P \cong Q_{2^n}$ of order $2^n$, 
  where $n \geq 3$. 
  Suppose that $G$ and $H$ have the same fusion system on $P$. 
  Write $M := \Sc(G \times H, \Delta P)$. 
  Then the pair $(M, M^*)$ induces a relatively $Z(P)$-stable equivalence of Morita type between the principal blocks of $kG$ and $kH$. 
\end{thm}
We finally consider an application of Theorem~\ref{main2} to the Brauer indecomposability of Scott modules. 
The Brauer indecomposability of Scott modules has been studied for several classes of $2$-groups, 
including dihedral, 
semidihedral and wreathed $2$-groups; 
see, for example, 
~\cite{kla,KT21,KT21wreathed}. 
\.I. Tuvay~\cite{Tuvay} also studied Scott modules with vertex $Q_{2^n} \times C_{2^m}$, 
where 
$C_{2^m}$ is a cyclic group of order $2^m$, 
$n \geq 3$ and $m \geq 1$, 
and established the Brauer indecomposability of these Scott modules. 
Since $m \geq 1$, 
this result does not include the case in which the vertex itself is a generalized quaternion group. 
\par
For finite groups with generalized quaternion Sylow $2$-subgroups, 
S.~Koshitani and C.~Lassueur~\cite{klb} classified the splendid Morita equivalence classes of principal blocks and showed that the relevant equivalences are induced by Scott modules. 
They also established the Brauer indecomposability of the Scott modules occurring in their splendid Morita equivalences. 
However, 
this does not determine the Brauer indecomposability of Scott modules associated with pairs of principal blocks that are not Morita equivalent. 
For example, 
it does not determine whether $\Sc(\SL(2,7) \times \SL(2,9), \Delta Q_{16})$ is Brauer indecomposable, 
since the principal blocks of $k\SL(2,7)$ and $k\SL(2,9)$ are not splendidly Morita equivalent. 
\par
Combining Theorem~\ref{main2} with the characterization of Brauer indecomposable Scott modules due to H.~Ishioka and N.~Kunugi~\cite{IK}, 
we obtain the following theorem. 
\begin{thm} \label{main3}
  Let $k$ be an algebraically closed field of characteristic $2$. 
  Let $G$ and $H$ be finite groups with a common generalized quaternion Sylow $2$-subgroup $P \cong Q_{2^n}$ of order $2^n$, 
  where $n \geq 3$. 
  If $G$ and $H$ have the same fusion system on $P$, 
  then the Scott module $\Sc(G \times H, \Delta P)$ is Brauer indecomposable. 
\end{thm}
In particular, 
$\SL(2,7)$ and $\SL(2,9)$ have a common Sylow $2$-subgroup $Q_{16}$ and the same fusion system on $Q_{16}$. 
Hence Theorem~\ref{main3} implies that 
$\Sc(\SL(2,7) \times \SL(2,9), \Delta Q_{16})$ is Brauer indecomposable. 
Thus, 
Theorem~\ref{main3} extends the scope of~\cite[Lemma 2.2]{klb}. 
\par
The proof of Theorem~\ref{main1} combines a gluing method, 
the result of~\cite{kls} on central extensions of Morita equivalences, 
and M\u arcu\c s' theorem on lifting Morita equivalences. 
We emphasize that the Brauer indecomposability of the relevant Scott module is not assumed 
in the proof of the implication (ii) $\Rightarrow$ (i) in Theorem~\ref{main1}. 
Instead, 
we prove its Brauer indecomposability under the assumptions in (ii). 
The proof of Theorem~\ref{main2} uses the classification of splendid Morita equivalence classes 
of principal blocks of finite groups with dihedral Sylow $2$-subgroups in~\cite{kla}, 
the classification of principal blocks with Klein four defect groups in~\cite{CEL}, 
and Theorem~\ref{main1}. 
Finally, 
the proof of Theorem~\ref{main3} combines Theorem~\ref{main2} 
and the result of~\cite{IK} on the Brauer indecomposability of Scott modules. 
\par
This paper is organized as follows. 
In Section 2, 
we introduce the notation and preliminaries. 
In Section 3, 
we prove Theorem~\ref{main1}. 
In Section 4, 
we prove Theorems~\ref{main2} and \ref{main3}. 
\section{Notation and Preliminaries}
\subsection{General notation and preliminaries}
Throughout this paper, 
unless otherwise stated, 
$G$ denotes a finite group and $k$ denotes an algebraically closed field of characteristic $p>0$. 
All modules are assumed to be finitely generated left modules. 
\par
We write $H \leq G$ if $H$ is a subgroup of a finite group $G$ and write $H \unlhd G$ if $H$ is a normal subgroup of $G$. 
In particular, we write $H \lneq G$ if $H$ is a proper subgroup of $G$. 
We denote by $Z(G)$ the {\it center} of $G$, 
and by $O_{p'}(G)$ the largest normal subgroup of $G$ whose order is not divisible by $p$. 
For a subgroup $H$ of $G$, 
let $C_G(H) := \{ g \in G \,\mid\, ghg^{-1} = h \text{ for any } h \in H\}$ denote the {\it centralizer} of $H$ in $G$ and 
$N_G(H) := \{ g \in G \,\mid\, gHg^{-1} = H \}$ the {\it normalizer} of $H$ in $G$, 
and set 
$$
\Delta H := \{ (h, h) \in G \times G \,\mid\, h \in H\}. 
$$ 
Let $[G/H]$ denote a set of representatives of the left cosets of $H$ in $G$. 
Moreover, 
for $g \in G, H \leq G$ and $h \in H$, 
we write ${}^{g}h := ghg^{-1}$ and ${}^{g}H := gHg^{-1}$. 
For $g \in G$, 
we denote by $c_g \colon G \to G$ the conjugation map defined by $c_g(x) = {}^gx$ for any $x \in G$. 
Let $\Aut_G(H) := \{ c_g \colon H \to H \,|\, g \in N_G(H) \}$. 
Then it is well known that $\Aut_G(H) \cong N_G(H)/C_G(H)$. 
For a positive integer $n$, 
we denote by $n_p$ the largest power of $p$ dividing $n$. 
\par
For a $p$-subgroup $P$ of $G$, 
let $\mathcal{F}_P(G)$ denote the {\it fusion system} of $G$ on $P$, 
that is, 
the category whose objects are the subgroups of $P$ and 
whose morphisms are the group homomorphisms induced by conjugation by elements of $G$. 
When dealing with fusion systems we follow the terminology in \cite[Section 8]{Lin18}. 
\begin{re}
  In~\cite{Lin18}, 
  the term "fusion system" refers exclusively to a saturated fusion system. 
  In contrast, 
  throughout this paper, 
  we distinguish between fusion systems and saturated fusion systems. 
\end{re}
Given a $p$-subgroup $P$ of $G$, 
a subgroup $Q$ of $P$ is said to be {\it fully $\mathcal{F}_P(G)$-centralized} 
if $|C_P(Q)| \geq |C_P(R)|$ for any subgroup $R$ of $P$ such that there is an isomorphism $Q \cong R$ in $\mathcal{F}_P(G)$; 
$Q$ is said to be {\it fully} $\mathcal{F}_P(G)$-{\it normalized} 
if $|N_P(Q)| \geq |N_P(R)|$ for any subgroup $R$ of $P$ such that there is an isomorphism $Q \cong R$ in $\mathcal{F}_P(G)$. 
A complete set of representatives of the $\mathcal{F}_P(G)$-conjugacy classes of subgroups of $P$ can be chosen to consist of fully $\mathcal{F}_P(G)$-normalized subgroups. 
We recall that if $P$ is a Sylow $p$-subgroup of $G$ then $\mathcal{F}_P(G)$ is saturated (see\cite[Theorem 8.1.7]{Lin18}). 
When $P$ is a Sylow $p$-subgroup of $G$, 
it is well known that if $Q$ is a fully $\mathcal{F}_P(G)$-normalized subgroup of $P$, 
then $Q$ is fully $\mathcal{F}_P(G)$-centralized. 
Moreover, 
it is known that being fully $\mathcal{F}_P(G)$-centralized and being fully $\mathcal{F}_P(G)$-normalized 
can be characterized as follows. 
\begin{pr}[\hspace{-0.1mm}{\cite[Proposition 8.1.4]{Lin18}}] \label{tokutyou normalized}
  Let $G$ be a finite group, $P$ a Sylow $p$-subgroup of $G$ and $Q$ a subgroup of $P$. 
  Then $Q$ is fully $\mathcal{F}_P(G)$-centralized (resp. fully $\mathcal{F}_P(G)$-normalized) if and only if 
  $C_P(Q)$ (resp. $N_P(Q)$) is a Sylow $p$-subgroup of $C_G(Q)$ (resp. $N_G(Q)$). 
\end{pr}
For $H \leq G$ and a $kG$-module $M$, 
let $\Res_H^G(M)$ denote the {\it restriction} of $M$ to $H$,  
and for a $kH$-module $N$, 
let $\Ind_H^G(N)$ denote the {\it induced $kG$-module} from $H$ to $G$. 
For a finite-dimensional $k$-vector space $M$, 
we denote by $M^* := \Hom_k(M,k)$ the {\it $k$-dual} of $M$. 
If $M$ is a left $kG$-module, 
then $M^*$ is regarded as a right $kG$-module. 
\par
We denote by $k_G$ the {\it trivial $kG$-module}, 
and by $B_0(G)$ the {\it principal block} of $kG$, 
that is, 
the unique block of $kG$ in which $k_G$ lies. 
For a subgroup $H$ of $G$, 
the induced $kG$-module $\Ind_H^G(k_H)$ has a unique indecomposable direct summand whose top contains $k_G$. 
We denote this summand by $\Sc(G, H)$ and call it the {\it Scott} $kG$-{\it module} with respect to $H$. 
A $kG$-module is called a $p$-{\it permutation module} if it is a direct summand of a finite direct sum of modules of the form $\Ind_H^G(k_H)$ where $H$ is a subgroup of $G$. 
The Scott $kG$-module $\Sc(G, H)$ is an indecomposable $p$-permutation module. 
It is a well-known fact that, if $Q$ is a Sylow $p$-subgroup of $H$ then $\Sc(G,H) \cong \Sc(G,Q)$ 
(see~\cite[Chapter I\hspace{-0.1em}V, Section 8, Corollary 8.5]{NT}). 
Therefore, it suffices to consider Scott modules with respect to $p$-subgroups of $G$. 
\par
For a $p$-subgroup $Q$ of $G$ and a $kG$-module $M$, 
the {\it Brauer construction} of $M$ with respect to $Q$ is the $kN_G(Q)$-module defined by 
$$
M(Q) = M^Q/\sum_{R \lneq Q}\Tr_R^Q(M^R)
$$
where 
$M^Q$ is the subspace of $Q$-fixed points of $M$ 
and $\Tr_R^Q \colon M^R \to M^Q$ is the $k$-linear map defined by $\Tr_R^Q(m) = \sum_{t \in [Q/R]} tm$ for any $m \in M^R$. 
We say that $M$ is \textit{Brauer indecomposable} if $M(Q)$ is indecomposable (or zero) as a $kC_G(Q)$-module for every $p$-subgroup $Q$ of $G$. 
This notion was introduced in~\cite{kkm}. 
We also use the notion of relative Brauer indecomposability introduced in~\cite{KN}. 
Let $M$ be a $kG$-module and $R$ a $p$-subgroup of $G$. 
We say that $M$ is {\it relatively $R$-Brauer indecomposable} if $M(Q)$ is indecomposable (or zero) as a $kC_G(Q)$-module for every $p$-subgroup $Q$ of $G$ containing $R$. 
For any $g \in G$, 
it follows from~\cite[Remark 6.2]{KN} that 
$M(Q)$ is indecomposable as a $kC_G(Q)$-module if and only if $M({}^{g}Q)$ is indecomposable as a $kC_G({}^{g}Q)$-module. 
Recall that, 
by definition of fully normalized subgroups, 
every $\mathcal{F}_P(G)$-conjugacy class of subgroups of $P$ contains a fully normalized representative. 
Therefore, 
to prove that $M$ is Brauer indecomposable (resp. relatively $R$-Brauer indecomposable), 
it suffices to verify the indecomposability of $M(Q)$ for every fully normalized subgroup $Q \leq P$ (resp. every fully normalized subgroup $Q$ of $P$ containing $R$). 
\par
The following facts are known about Scott modules. 
\begin{pr}[{cf.~\cite[proof of Theorem 1.3]{IK}, \cite[Lemma 6.5]{KN} and \cite[Lemma 2.3]{Tuvay}}] \label{fully normalized and construction}
  Let $G$ be a finite group and $P$ a $p$-subgroup of $G$ such that $\mathcal{F}_P(G)$ is saturated. 
  Let $Q$ be a fully $\mathcal{F}_P(G)$-normalized subgroup of $P$. 
  Then the following statements hold: 
  \begin{enumerate}[label=(\roman*)]
  \item $\Sc(N_G(Q), N_P(Q))$ is isomorphic to a direct summand of $\Sc(G,P)(Q)$; 
  \item $\Sc(C_G(Q), C_P(Q))$ is isomorphic to a direct summand of $\Res_{C_G(Q)}^{N_G(Q)}(\Sc(G,P)(Q))$. 
  \end{enumerate}
\end{pr}
Let $W$ be a $kG$-module. 
We say that a $kG$-module $U$ is {\it relatively $W$-projective} 
if $U$ is a direct summand of the $kG$-module $W\otimes_k V$ for some $kG$-module $V$ 
(see \cite[Section 8]{Carlson96}). 
For a subgroup $H$ of $G$, 
a $kG$-module $U$ is relatively $H$-projective 
if and only if $U$ is relatively $\Ind_H^G(k_H)$-projective. 
Indeed, 
we have 
$$
\Ind_H^G(k_H) \otimes_k V \cong (kG \otimes_{kH} k_H) \otimes_k V \cong kG \otimes_{kH} \Res_H^G(V)
$$
for some $kG$-module $V$. 
Therefore, 
relative projectivity to modules generalizes relative projectivity to subgroups. 
\par
For $kG$-modules $U$ and $V$, 
we write $\Hom_{kG}^W(U,V)$ for the $k$-subspace of $\Hom_{kG}(U,V)$ consisting of all homomorphisms each of which factors through a 
$W$-projective $kG$-module. 
Moreover, 
we define the 
{\it $W$-stable category} $\stmo^W(kG)$, 
whose objects are the same as those of $\mo(kG)$ 
and whose morphisms are given by 
$$
\stHom_{kG}^W(U,V) = \Hom_{kG}(U,V)/\Hom_{kG}^W(U,V). 
$$
For a block $B$ of $kG$, 
let $\stmo^W(B)$ denote the full subcategory of $\stmo^W(kG)$ whose objects are all finitely generated $B$-modules.
\begin{df}[\hspace{-0.1mm}{\cite[Definition 5.1]{WZ}}]
  Let $G$ and $H$ be finite groups and $B_1$ and $B_2$ blocks of $kG$ and $kH$, respectively. 
  Let $W_1$ be a $kG$-module and $W_2$ a $kH$-module. 
  For a $B_1$-$B_2$-bimodule $M$ and a $B_2$-$B_1$-bimodule $N$, 
  we say that the pair $(M,N)$ induces a {\it relatively $(W_1,W_2)$-stable equivalence of Morita type} between $B_1$ and $B_2$ if 
  $M$ and $N$ are finitely generated projective as left modules and right modules with the property that there are isomorphisms 
  $$
  M\otimes_{B_2}N \cong B_1 \oplus X
  $$
  of $B_1$-$B_1$-bimodules and 
  $$
  N\otimes_{B_1}M \cong B_2 \oplus Y
  $$
  of $B_2$-$B_2$-bimodules, 
  where $X$ is a $W_1 \otimes_k W_1^*$-projective $k(G \times G)$-module 
  and $Y$ is a $W_2 \otimes_k W_2^*$-projective $k(H \times H)$-module.  \par
  Furthermore, 
  suppose that $B_1$ and $B_2$ have a common defect group $P$. 
  For a subgroup $Q$ of $P$, 
  we say that $(M,N)$ induces a {\it relatively $Q$-stable equivalence of Morita type} between $B_1$ and $B_2$ 
  if $(M,N)$ induces a relatively $(\Ind_Q^{G}(k_Q), \Ind_Q^{H}(k_Q))$-stable equivalence of Morita type between $B_1$ and $B_2$. 
\end{df}
\begin{re} \label{fusion remark}
  Note that, 
  in general, 
  a relatively stable equivalence of Morita type does not necessarily induce 
  a triangulated equivalence between the corresponding relatively stable categories. 
  However, 
  by \cite[Corollary 4.6]{KN}, 
  if $\mathcal{F}_P(G) = \mathcal{F}_P(H)$ and 
  $M$ and $N$ are $\Delta P$-projective $p$-permutation modules, 
  then whenever $(M,N)$ induces a relatively $Q$-stable equivalence of Morita type between $B_1$ and $B_2$, 
  the functors $M\otimes_{B_2}-$ and $N \otimes_{B_1}-$ induce a triangulated equivalence between $\stmo^Q(B_1)$ and $\stmo^Q(B_2)$, 
  where $\stmo^Q(B_1) = \stmo^{\Ind_Q^{G}(k_Q)}(B_1)$ and $\stmo^Q(B_2) = \stmo^{\Ind_Q^H(k_Q)}(B_2)$. 
\end{re}
Since $\{1\}$-projective $kG$-modules are projective $kG$-modules, 
it follows immediately from the definition that a relatively stable equivalence of Morita type 
is a generalization of a stable equivalence of Morita type. 
\par
By convention, 
if a pair $(M, M^*)$ induces a Morita equivalence, 
a stable equivalence of Morita type, 
or a relatively $Q$-stable equivalence of Morita type, 
we say that $M$ induces the corresponding equivalence.
\subsection{Notation and preliminaries relative to a central p-subgroup}
Throughout this paper, 
we use the following notation. 
Let $G$ be a finite group, 
$P$ a $p$-subgroup of $G$ and $Z \leq P \cap Z(G)$. 
We write $\overline{G} := G/Z, \overline{P} := P/Z$ 
and, 
for every subgroup $Q$ of $P$ containing $Z$, 
$\overline{Q} := Q/Z$. 
Conversely, 
if $\overline{Q} \leq \overline{P}$, 
then $Q$ denotes the pre-image of $\overline{Q}$ under the canonical quotient map $P \to \overline{P}$. 
For $g \in G$, 
we set $\overline{g} := gZ \in \overline{G}$. 
\par
Recall that, 
if $P$ is a Sylow $p$-subgroup of $G$, 
then the fusion system $\mathcal{F}_P(G)$ is saturated. 
In this setting, 
let $\mathcal{F} := \mathcal{F}_P(G)$. 
Since $Z \unlhd G$, 
\cite[Proposition 8.3.11(iii)]{Lin18} implies that 
$\mathcal{F} = N_{\mathcal{F}}(Z)$, 
where $N_{\mathcal{F}}(Z)$ denotes the normalizer of $Z$ in $\mathcal{F}$ (see~\cite[Section 8.3]{Lin18}). 
Therefore, 
by~\cite[Proposition 8.4.6]{Lin18}, 
we have 
$$
\mathcal{F}_{\overline{P}}(\overline{G}) = \mathcal{F}/Z, 
$$
where $\mathcal{F}/Z$ denotes the quotient of the fusion system $\mathcal{F}$ by $Z$ (see~\cite[Definition 8.4.1]{Lin18}). 
Furthermore, 
by Proposition \ref{tokutyou normalized}, 
$Z$ is fully $\mathcal{F}$-centralized since $C_P(Z) = P$ is a Sylow $p$-subgroup of $C_G(Z) = G$. 
Then \cite[Proposition 8.3.11(ii)]{Lin18} implies that 
$\mathcal{F} = C_{\mathcal{F}}(Z)$, 
where $C_{\mathcal{F}}(Z)$ denotes the centralizer of $Z$ in $\mathcal{F}$ (see~\cite[Section 8.3]{Lin18}). 
\par
Suppose now that $G$ and $H$ are finite groups having a common $p$-subgroup $P$ and that $Z \leq P \cap Z(G) \cap Z(H)$. 
We additionally write $\overline{H} := H/Z$ and regard $\overline{P} = P/Z$ as a common $p$-subgroup of $\overline{G}$ and $\overline{H}$. 
For a $k(G \times H)$-module $U$, 
we set 
$$
\overline{U} := k\overline{G} \otimes_{kG} U \otimes_{kH} k\overline{H}, 
$$ 
where the $kG$-action on $k\overline{G}$ and the $kH$-action on $k\overline{H}$ are induced by the canonical quotient maps. 
Note that a block $B$ of $kG$ may be regarded as a $k(G \times G)$-module. 
Then $\overline{B}$ is a block of $k\overline{G}$. 
In particular, 
$\overline{B_0(G)} \cong B_0(\overline{G})$ (see~\cite[Chapter V, Section 8, Theorem 8.11]{NT}). 
Moreover, 
if $U$ is a relatively $\Delta P$-projective $p$-permutation $k(G \times H)$-module, 
then $\overline{U}$ is a relatively $\Delta \overline{P}$-projective $p$-permutation $k(\overline{G} \times \overline{H})$-module. 
Indeed, 
since $U$ is a direct summand of $\Ind_{\Delta P}^{G \times H}(k_{\Delta P}) \cong kG \otimes_{kP} kH$, 
it follows that 
$\overline{U}$ is a direct summand of $k\overline{G} \otimes_{k\overline{P}} k\overline{H}$. 
In particular, 
for the Scott $k(G \times H)$-module $M := \Sc(G \times H, \Delta P)$, 
the Scott $k(\overline{G} \times \overline{H})$-module $\mathfrak{M} := \Sc(\overline{G} \times \overline{H}, \Delta \overline{P})$ is a 
direct summand of $\overline{M}$. 
Note that, 
in general, 
$\mathfrak{M}$ and $\overline{M}$ are not necessarily isomorphic as $k(\overline{G} \times \overline{H})$-modules. 
\par
Assume that $P$ is a common Sylow $p$-subgroup of $G$ and $H$. 
In this situation, 
the following result is known for 
central $p$-extensions of Morita equivalences induced by Scott modules. 
\begin{thm}[\hspace{-0.1mm}{\cite[Proposition 3.3(b)]{klb}} and {\cite[Theorem A.2]{kls}}] \label{Morita pullback}
  Let $G$ and $H$ be finite groups with a common Sylow $p$-subgroup $P$. 
  Assume that $Z$ is a subgroup of $P$ such that $Z \leq Z(G) \cap Z(H)$. 
  Then the following assertions are equivalent: 
  \begin{enumerate}[label=(\roman*)]
    \item $\Sc(G \times H, \Delta P)$ induces a Morita equivalence between $B_0(G)$ and $B_0(H)$; 
    \item $\Sc(\overline{G} \times \overline{H}, \Delta \overline{P})$ induces a Morita equivalence between $B_0(\overline{G})$ and $B_0(\overline{H})$. 
  \end{enumerate}
\end{thm}
Recall that a splendid Morita equivalence is a Morita equivalence induced by a pair consisting of a $p$-permutation bimodule and its dual (see~\cite[Section 9.7]{Lin18}). 
Whenever $G$ and $H$ have a non-trivial common central $p$-subgroup $Z$, 
the splendid stable equivalences of Morita type between $B_0(G)$ and $B_0(H)$ 
are actually the splendid Morita equivalences between $B_0(G)$ and $B_0(H)$ (see~\cite[Proposition 4.2]{Lin01}). 
Thus, 
it is natural to ask what happens when 
the pair $(M, M^*)$, 
where $M := \Sc(G\times H, \Delta P)$, 
induces a relatively stable equivalence of Morita type between $B_0(G)$ and $B_0(H)$. 
The following theorem 
is useful for considering this question. 
\begin{thm}[\hspace{-0.1mm}{\cite[Theorem 1.1]{KN}}] \label{Z-hariawase}
  Let $G$ and $H$ be finite groups with a common Sylow $p$-subgroup $P$ such that 
  $\mathcal{F}_P(G) = \mathcal{F}_P(H)$, 
  and let $M := \Sc(G \times H, \Delta P)$ be 
  the Scott $k(G \times H)$-module with respect to $\Delta P$. 
  Assume that $Z$ is a subgroup of $P$ such that $Z \leq Z(G) \cap Z(H)$. 
  Then the following assertions are equivalent. 
  \begin{enumerate}[label=(\roman*)]
    \item The $B_0(G)$-$B_0(H)$-bimodule $M$ induces a relatively $Z$-stable equivalence of Morita type between $B_0(G)$ and $B_0(H)$. 
    \item For any subgroup $Q$ of $P$ properly containing $Z$, $M(\Delta Q)$ induces a Morita equivalence between $B_0(C_{G}(Q))$ and $B_0(C_{H}(Q))$. 
  \end{enumerate} 
\end{thm}
Brou\'{e}'s theorem follows 
as a special case of Theorem~\ref{Z-hariawase}. 
\begin{thm}[\hspace{-0.1mm}{\cite[Theorem 6.3]{Broue}}, see also {\cite[Theorem 3.1]{Lin01}}] \label{Broue hariawase}
  Let $G$ and $H$ be finite groups with a common Sylow $p$-subgroup $P$ such that $\mathcal{F}_P(G) = \mathcal{F}_P(H)$. 
  Let $M := \Sc(G\times H, \Delta P)$ be the Scott $k(G \times H)$-module with respect to $\Delta P$. 
  Then the following assertions are equivalent. 
  \begin{enumerate}[label=(\roman*)]
    \item The $B_0(G)$-$B_0(H)$-bimodule $M$ induces a stable equivalence of Morita type between $B_0(G)$ and $B_0(H)$. 
    \item For any non-trivial subgroup $Q$ of $P$, 
          $M(\Delta Q)$ induces a Morita equivalence between $B_0(C_G(Q))$ and $B_0(C_H(Q))$. 
  \end{enumerate}
\end{thm}
\begin{re}
  Throughout the remainder of this paper, 
  we shall use Brou\'{e}'s theorem without explicit reference. 
\end{re}
We record the following remark on the Brauer indecomposability of Scott modules. 
\begin{re} \label{remark : Brauer indec}
  Let $G$ be a finite group, 
  $P$ a $p$-subgroup of $G$ and $M := \Sc(G, P)$ the Scott $kG$-module with respect to $P$. 
  Assume that $Z$ is a subgroup of $P \cap Z(G)$. 
  In this situation, 
  $Z$ acts trivially on $M$. 
  Hence 
  the following assertions are equivalent by~\cite[Theorem 1.1]{kt}. 
  \begin{enumerate}[label=(\roman*)]
    \item The $kG$-module $M$ is Brauer indecomposable. 
    \item For any subgroup $Q$ of $P$ such that $Z \lneq Q$, 
          $M(Q)$ is indecomposable as a $k(C_G(Q))$-module. 
  \end{enumerate}
\end{re}

\section{Proof of Theorem~\ref{main1}}
In this section, 
we prove Theorem~\ref{main1}. 
\par
The implication (i) $\Rightarrow$ (ii) in Theorem~\ref{main1} can be proved in the same way as the implication (i) $\Rightarrow$ (ii) in~\cite[Theorem A.2]{kls}. 
It remains to prove that the implication (ii) $\Rightarrow$ (i) holds. 
We use the notation of Theorem~\ref{main1}. 
If $\mathfrak{M}$ induces a stable equivalence of Morita type between $B_0(\overline{G})$ and $B_0(\overline{H})$, 
then $\mathfrak{M}(\Delta \overline{Q})$ induces a Morita equivalence between $B_0(C_{\overline{G}}(\overline{Q}))$ and $B_0(C_{\overline{H}}(\overline{Q}))$ 
for any non-trivial subgroup $\overline{Q}$ of $\overline{P}$. 
Now, 
our aim here is to obtain a Morita equivalence at the level of $C_G(Q)$ from a Morita equivalence after taking the quotient by $Z$. 
For this purpose, 
we use Theorem~\ref{Morita pullback} together with a result of A.~M\u arcu\c s. 
The following statement is an immediate consequence of~\cite[Theorem 3.4]{Marcus96}. 
\begin{thm}[see~{\cite[Theorem 3.4]{Marcus96}}] \label{Marcus}
  Let $\tilde{X}$ and $\tilde{Y}$ be finite groups, 
  and let $X$ and $Y$ be normal subgroups of $\tilde{X}$ and $\tilde{Y}$, 
  respectively. 
  Suppose that $\tilde{X}/X \cong \tilde{Y}/Y$, 
  and fix an isomorphism $\alpha \colon \tilde{X}/X \to \tilde{Y}/Y$. 
  Let $e \in Z(kX)$ be a $\tilde{X}$-stable block idempotent of $kX$, 
  and let $f$ be a $\tilde{Y}$-stable block idempotent of $kY$. 
  Set 
  $$
  \Delta_{\alpha} := \{(\tilde{x}, \tilde{y}) \in \tilde{X} \times \tilde{Y} \,|\, \alpha(\tilde{x}X) = \tilde{y}Y\}. 
  $$
  Then $X \times Y \leq \Delta_{\alpha} \leq \tilde{X} \times \tilde{Y}$. 
  Let $M$ be a $kXe$-$kYf$-bimodule inducing a Morita equivalence between $kXe$ and $kYf$. 
  Regard $M$ as a $k(X \times Y)$-module via 
  $$
  (x,y)m = xmy^{-1}
  $$
  for any $x \in X, y \in Y$ and any $m \in M$. 
  Suppose that there exists a $k\Delta_{\alpha}$-module $\widetilde{M}$ such that 
  $\Res_{X \times Y}^{\Delta_{\alpha}}(\widetilde{M}) \cong M$ as $k(X \times Y)$-modules. 
  Then $e\Ind_{\Delta_{\alpha}}^{\tilde{X} \times \tilde{Y}}(\widetilde{M})f$ induces a Morita equivalence between $k\tilde{X}e$ and $k\tilde{Y}f$. 
\end{thm}
We explain how Theorem~\ref{Marcus} follows from~\cite[Theorem 3.4]{Marcus96}. 
The diagonal subalgebra $\Delta$ of $A = k\tilde{X}e \otimes_k k\tilde{Y}f$ appearing in the notation of~\cite{Marcus96} is identified with $ek\Delta_{\alpha}f$. 
Moreover, 
the induced bimodule $A \otimes_{\Delta} M$ is identified with $e\Ind_{\Delta_{\alpha}}^{\tilde{X} \times \tilde{Y}}(\widetilde{M})f$. 
\par
To prove Theorem~\ref{main1}, 
we apply Theorem~\ref{Marcus} to $\tilde{X} = N_G(Q)$ and $X = C_G(Q)$. 
We first determine the subgroup $\Delta_{\alpha}$ of $N_G(Q) \times N_H(Q)$ arising in this setting. 
\begin{lem} \label{gamma kettei lemma}
  Let $G$ and $H$ be finite groups with a common $p$-subgroup $P$ such that $\mathcal{F}_P(G) = \mathcal{F}_P(H)$. 
  Let $Q$ be a non-trivial subgroup of $P$. 
  Let $\alpha \colon N_G(Q)/C_G(Q) \to N_H(Q)/C_H(Q)$ be the isomorphism obtained through the canonical identifications 
  $$
  N_G(Q)/C_G(Q) \cong \Aut_G(Q) = \Aut_H(Q) \cong N_H(Q)/C_H(Q). 
  $$
  Then we have $\Delta_{\alpha} = N_{G \times H}(\Delta Q)$. 
\end{lem}
\begin{proof}
  Let $Q$ be a non-trivial subgroup of $P$. 
  Note that the isomorphism 
  $N_G(Q)/C_G(Q) \cong \Aut_G(Q)$ is given by $gC_G(Q) \mapsto c_g$. 
  The same holds 
  for $H$. 
  For $(g, h) \in N_G(Q) \times N_H(Q)$, 
  the definition of $\alpha$ gives $\alpha(gC_G(Q)) = hC_H(Q)$ if and only if $c_g = c_h$. 
  This is equivalent to 
  $$
  (g, h)(u, u)(g, h)^{-1} \in \Delta Q
  $$
  for every $u \in Q$, 
  and hence to 
  $(g, h) \in N_{G \times H}(\Delta Q)$. 
  Therefore, 
  we have 
  \begin{align*}
    \Delta_{\alpha} 
    &= \{(g, h) \in N_G(Q) \times N_H(Q) \,|\, \alpha(gC_G(Q)) = hC_H(Q)\} \\
    &= \{(g, h) \in N_G(Q) \times N_H(Q) \,|\, (g,h)\Delta Q(g,h)^{-1} = \Delta Q\} \\
    &= N_{G \times H}(\Delta Q). 
  \end{align*}
\end{proof}
We are now ready to prove Theorem~\ref{main1}. 
\begin{proof}[Proof of Theorem~\ref{main1}]
Set $B_1 := B_0(G), B_2 := B_0(H)$ and $N := M^* = \Sc(H \times G, \Delta P)$. 
First, 
suppose that the pair $(M, N)$ induces a relatively $Z$-stable equivalence of Morita type between $B_1$ and $B_2$. 
We prove that the pair $(\mathfrak{M}, \mathfrak{M}^*)$ induces a stable equivalence of Morita type between $B_0(\overline{G})$ and $B_0(\overline{H})$. 
Indeed, 
we have an isomorphism  
$M\otimes_{B_2} N \cong B_1 \oplus X$ 
of $k(G \times G)$-modules, 
where $X$ is a $\Delta Z$-projective $k(G \times G)$-module. 
Note that $\overline{B}_1 = k\overline{G} \otimes_{kG} B_1 \otimes_{kG} k\overline{G} \cong B_0(\overline{G})$ as $k(\overline{G} \times \overline{G})$-modules 
and similarly $\overline{B}_2 \cong B_0(\overline{H})$ as $k(\overline{H} \times \overline{H})$-modules. 
By the same arguments as in the proof of the implication (i) $\Rightarrow$ (ii) of~\cite[Theorem A.2]{kls}, 
there are isomorphisms 
\begin{align*}
    \overline{M}\otimes_{\overline{B}_2} \overline{N} 
    &\cong \overline{M}\otimes_{k\overline{H}} \overline{N} \\
    &\cong (k\overline{G}\otimes_{kG}M\otimes_{kH}k\overline{H}) \otimes_{k\overline{H}} 
    (k\overline{H}\otimes_{kH}N\otimes_{kG}k\overline{G}) \\
    &\cong k\overline{G} \otimes_{kG}(M\otimes_{kH}k\overline{H})\otimes_{kH} 
    N \otimes_{kG}k\overline{G} \\
    &\cong k\overline{G} \otimes_{kG}(k\overline{G} \otimes_{kG}M)\otimes_{kH} 
    N \otimes_{kG}k\overline{G} \\
    &\cong (k\overline{G}\otimes_{kG}k\overline{G})\otimes_{kG}M\otimes_{kH}N\otimes_{kG}k\overline{G} \\
    &\cong (k\overline{G}\otimes_{k\overline{G}}k\overline{G})\otimes_{kG}M 
    \otimes_{kH}N\otimes_{kG}k\overline{G} \\
    &\cong k\overline{G}\otimes_{kG}(M\otimes_{kH}N)\otimes_{kG}k\overline{G} \\
    &\cong k\overline{G}\otimes_{kG}(B_1 \oplus X) \otimes_{kG}k\overline{G} \\
    &\cong \overline{B}_1 \oplus \overline{X} 
\end{align*}
of $k(\overline{G} \times \overline{G})$-modules. 
Since $X$ is relatively $\Delta Z$-projective, 
$\overline{X}$ is projective.  
The same holds for $\overline{N} \otimes_{\overline{B}_1} \overline{M}$ and thus the pair $(\overline{M}, \overline{N})$ induces a stable equivalence of Morita type between $\overline{B}_1$ and $\overline{B}_2$. 
Recall that $\mathfrak{M}$ is an indecomposable direct summand of $\overline{M}$, 
and similarly, 
$\mathfrak{M}^*$ is an indecomposable direct summand of $\overline{N}$. 
By~\cite[Lemma 5.3]{KN}, 
there is an isomorphism 
$$
\mathfrak{M} \otimes_{\overline{B}_2} \mathfrak{M}^* \cong \overline{B}_1 \oplus \mathfrak{X}, 
$$
of $\overline{B}_1$-$\overline{B}_1$-bimodules. 
Since $\mathfrak{M}$ and $\mathfrak{M}^*$ are direct summands of $\overline{M}$ and $\overline{N}$, 
respectively, 
the $\overline{B}_1$-$\overline{B}_1$-bimodule $\mathfrak{M} \otimes_{\overline{B}_2} \mathfrak{M}^*$ is a direct summand of $\overline{M}\otimes_{\overline{B}_2} \overline{N} \cong \overline{B}_1 \oplus \overline{X}$. 
Comparing these decompositions and applying the Krull--Schmidt theorem, 
we conclude that $\mathfrak{X}$ is isomorphic to a direct summand of $\overline{X}$. 
Since $\overline{X}$ is a projective $k(\overline{G} \times \overline{G})$-module, 
so is $\mathfrak{X}$. 
Therefore, 
it follows that the pair $(\mathfrak{M}, \mathfrak{M}^*)$ induces a stable equivalence of Morita type between $B_0(\overline{G})$ and $B_0(\overline{H})$. 
  \par
  We now assume that (ii) holds. 
  Then $\mathfrak{M}$ induces a stable equivalence of Morita type between $B_0(\overline{G})$ and $B_0(\overline{H})$. 
  Let $Q$ be a subgroup of $P$ such that $Z \lneq Q$. 
  By Theorem~\ref{Z-hariawase}, 
  in order to prove (i), 
  it suffices to show that $M(\Delta Q)$ induces a Morita equivalence between $B_0(C_G(Q))$ and $B_0(C_H(Q))$. 
  We may assume that $Q$ is fully normalized. 
  Then $\overline{Q}$ is also fully normalized, 
  in particular, 
  it is fully centralized. 
  Hence, 
  by Proposition~\ref{tokutyou normalized}, 
  we have that $N_{\overline{P}}(\overline{Q})$ is a common Sylow $p$-subgroup of $N_{\overline{G}}(\overline{Q})$ and $N_{\overline{H}}(\overline{Q})$, 
  and $C_{\overline{P}}(\overline{Q})$ is a common Sylow $p$-subgroup of $C_{\overline{G}}(\overline{Q})$ and $C_{\overline{H}}(\overline{Q})$. 
  Since $\mathfrak{M}$ induces a stable equivalence of Morita type between $B_0(\overline{G})$ and $B_0(\overline{H})$, 
  $\mathfrak{M}(\Delta \overline{Q})$ induces a Morita equivalence between $B_0(C_{\overline{G}}(\overline{Q}))$ and $B_0(C_{\overline{H}}(\overline{Q}))$. 
  Thus, 
  we have that $\Res_{C_{\overline{G}}(\overline{Q}) \times C_{\overline{H}}(\overline{Q})}^{N_{\overline{G} \times \overline{H}}(\Delta \overline{Q})}(\mathfrak{M}(\Delta \overline{Q}))$ is indecomposable. 
  It follows from Proposition~\ref{fully normalized and construction}(ii) that there exists an isomorphism 
  $$
  \Res_{C_{\overline{G}}(\overline{Q}) \times C_{\overline{H}}(\overline{Q})}^{N_{\overline{G} \times \overline{H}}(\Delta \overline{Q})}(\mathfrak{M}(\Delta \overline{Q})) \cong \Sc(C_{\overline{G}}(\overline{Q}) \times C_{\overline{H}}(\overline{Q}), \Delta C_{\overline{P}}(\overline{Q}))
  $$
  of $k(C_{\overline{G}}(\overline{Q}) \times C_{\overline{H}}(\overline{Q}))$-modules. 
  Set $\widetilde{\mathfrak{M}} := \mathfrak{M}(\Delta \overline{Q})$ as a $kN_{\overline{G} \times \overline{H}}(\Delta \overline{Q})$-module. 
  We note that $\widetilde{\mathfrak{M}}$ is indecomposable since $\Res_{C_{\overline{G}}(\overline{Q}) \times C_{\overline{H}}(\overline{Q})}^{N_{\overline{G} \times \overline{H}}(\Delta \overline{Q})}(\widetilde{\mathfrak{M}})$ is indecomposable. 
  It follows from Proposition~\ref{fully normalized and construction}(i) that there exists an isomorphism 
  $$
  \widetilde{\mathfrak{M}} \cong \Sc(N_{\overline{G} \times \overline{H}}(\Delta \overline{Q}), \Delta N_{\overline{P}}(\overline{Q}))
  $$
  of $kN_{\overline{G} \times \overline{H}}(\Delta \overline{Q})$-modules. 
  Since $\mathcal{F}_{\overline{P}}(\overline{G}) = \mathcal{F}_{\overline{P}}(\overline{H})$, 
  Lemma~\ref{gamma kettei lemma} yields $\Delta_{\alpha} = N_{\overline{G} \times \overline{H}}(\Delta \overline{Q})$, 
  where 
  $$
  \alpha \colon N_{\overline{G}}(\overline{Q})/C_{\overline{G}}(\overline{Q}) \to N_{\overline{H}}(\overline{Q})/C_{\overline{H}}(\overline{Q})
  $$ 
  is the isomorphism defined in Lemma~\ref{gamma kettei lemma}. 
  Set $\mathfrak{M}_{\overline{Q}} := \Sc(C_{\overline{G}}(\overline{Q}) \times C_{\overline{H}}(\overline{Q}), \Delta C_{\overline{P}}(\overline{Q}))$. 
  Then $\mathfrak{M}_{\overline{Q}}$ induces a Morita equivalence between $B_0(C_{\overline{G}}(\overline{Q}))$ and $B_0(C_{\overline{H}}(\overline{Q}))$ 
  and $\Res_{C_{\overline{G}}(\overline{Q}) \times C_{\overline{H}}(\overline{Q})}^{N_{\overline{G} \times \overline{H}}(\Delta \overline{Q})}(\widetilde{\mathfrak{M}}) \cong \mathfrak{M}_{\overline{Q}}$. 
  Let $\overline{e}$ be the block idempotent of $kN_{\overline{G}}(\overline{Q})$ such that $kN_{\overline{G}}(\overline{Q})\overline{e} = B_0(N_{\overline{G}}(\overline{Q}))$, 
  and let $\overline{f}$ be the block idempotent of $kN_{\overline{H}}(\overline{Q})$ such that $kN_{\overline{H}}(\overline{Q})\overline{f} = B_0(N_{\overline{H}}(\overline{Q}))$. 
  Then Theorem~\ref{Marcus} shows that 
  $\overline{e}\Ind_{N_{\overline{G} \times \overline{H}}(\Delta \overline{Q})}^{N_{\overline{G}}(\overline{Q}) \times N_{\overline{H}}(\overline{Q})}(\widetilde{\mathfrak{M}})\overline{f}$ induces a Morita equivalence between $B_0(N_{\overline{G}}(\overline{Q}))$ and $B_0(N_{\overline{H}}(\overline{Q}))$. 
  Set $\mathfrak{X} := \overline{e}\Ind_{N_{\overline{G} \times \overline{H}}(\Delta \overline{Q})}^{N_{\overline{G}}(\overline{Q}) \times N_{\overline{H}}(\overline{Q})}(\widetilde{\mathfrak{M}})\overline{f}$. 
  Then $\mathfrak{X}$ is an indecomposable $k(N_{\overline{G}}(\overline{Q}) \times N_{\overline{H}}(\overline{Q}))$-module. 
  Since $\widetilde{\mathfrak{M}} \cong \Sc(N_{\overline{G} \times \overline{H}}(\Delta \overline{Q}), \Delta N_{\overline{P}}(\overline{Q}))$, 
  the Scott module 
  $\Sc(N_{\overline{G}}(\overline{Q}) \times N_{\overline{H}}(\overline{Q}), \Delta N_{\overline{P}}(\overline{Q}))$ is isomorphic to a direct summand of 
  $\Ind_{N_{\overline{G} \times \overline{H}}(\Delta \overline{Q})}^{N_{\overline{G}}(\overline{Q}) \times N_{\overline{H}}(\overline{Q})}(\widetilde{\mathfrak{M}})$ by~\cite[Chapter I\hspace{-0.1em}V, Section 8, Theorem 8.6]{NT}. 
  Moreover, 
  we have $\overline{e}\Sc(N_{\overline{G}}(\overline{Q}) \times N_{\overline{H}}(\overline{Q}), \Delta N_{\overline{P}}(\overline{Q}))\overline{f} = \Sc(N_{\overline{G}}(\overline{Q}) \times N_{\overline{H}}(\overline{Q}), \Delta N_{\overline{P}}(\overline{Q}))$. 
  Hence $\Sc(N_{\overline{G}}(\overline{Q}) \times N_{\overline{H}}(\overline{Q}), \Delta N_{\overline{P}}(\overline{Q}))$ is isomorphic to a direct summand of $\mathfrak{X}$. 
  Thus we have an isomorphism 
  $$
  \mathfrak{X} \cong \Sc(N_{\overline{G}}(\overline{Q}) \times N_{\overline{H}}(\overline{Q}), \Delta N_{\overline{P}}(\overline{Q}))
  $$
  of $k(N_{\overline{G}}(\overline{Q}) \times N_{\overline{H}}(\overline{Q}))$-modules. 
  We note that $N_{\overline{G}}(\overline{Q}) = N_G(Q)/Z, N_{\overline{H}}(\overline{Q}) = N_H(Q)/Z$ and $N_{\overline{P}}(\overline{Q}) = N_P(Q)/Z$. 
  Set $X := \Sc(N_G(Q) \times N_H(Q), \Delta N_P(Q))$. 
  Since $\mathfrak{X}$ induces a Morita equivalence between $B_0(N_{\overline{G}}(\overline{Q}))$ and $B_0(N_{\overline{H}}(\overline{Q}))$, 
  $X$ induces a Morita equivalence between $B_0(N_G(Q))$ and $B_0(N_H(Q))$ by Theorem~\ref{Morita pullback}. 
  Hence $X(\Delta Q)$ induces a Morita equivalence between $B_0(C_G(Q))$ and $B_0(C_H(Q))$, 
  which implies that $\Res_{C_G(Q) \times C_H(Q)}^{N_{G \times H}(\Delta Q)}(X(\Delta Q))$ is indecomposable. 
  It follows that $X(\Delta Q)$ is indecomposable as a $kN_{G \times H}(\Delta Q)$-module. 
  Since $N_{N_G(Q) \times N_H(Q)}(\Delta Q) = N_{G \times H}(\Delta Q)$ and $N_{N_P(Q)}(Q) = N_P(Q)$, 
  Proposition~\ref{fully normalized and construction}(i) yields an isomorphism 
  $$
  X(\Delta Q) \cong \Sc(N_{G \times H}(\Delta Q), \Delta N_{P}(Q))
  $$
  of $kN_{G \times H}(\Delta Q)$-modules. 
  Moreover, 
  Proposition~\ref{fully normalized and construction}(ii) yields an isomorphism 
  $$
  \Res_{C_G(Q) \times C_H(Q)}^{N_{G \times H}(\Delta Q)}(X(\Delta Q)) \cong \Sc(C_G(Q) \times C_H(Q), \Delta C_P(Q))
  $$
  of $k(C_G(Q) \times C_H(Q))$-modules. 
  \par
  Therefore, 
  for each fully normalized subgroup $Q$ of $P$ properly containing $Z$, 
  the Scott module $\Sc(C_G(Q) \times C_H(Q), \Delta C_P(Q))$ induces a Morita equivalence between $B_0(C_G(Q))$ and $B_0(C_H(Q))$ and we have an isomorphism 
  $$
  \Res_{C_G(Q) \times C_H(Q)}^{N_{G \times H}(\Delta Q)}(\Sc(N_{G \times H}(\Delta Q), \Delta N_P(Q))) \cong \Sc(C_G(Q) \times C_H(Q), \Delta C_P(Q))
  $$
  of $k(C_G(Q) \times C_H(Q))$-modules. 
  It follows that $\Res_{C_G(Q) \times C_H(Q)}^{N_{G \times H}(\Delta Q)}(\Sc(N_{G \times H}(\Delta Q), \Delta N_P(Q)))$ is indecomposable for every fully normalized subgroup $Q$ of $P$ properly containing $Z$. 
  If $Q = Z$, 
  then 
  $$
  \Res_{C_G(Q) \times C_H(Q)}^{N_{G \times H}(\Delta Q)}(\Sc(N_{G \times H}(\Delta Q), \Delta N_P(Q))) \cong \Sc(G \times H, \Delta P), 
  $$
  which is indecomposable. 
  Hence, 
  by~\cite[Theorem 1.3]{KN}, 
  $M$ is relatively $\Delta Z$-Brauer indecomposable. 
  Then, 
  by~\cite[Lemma 6.3]{KN}, 
  $M(\Delta Q)$ is indecomposable (or zero) as a $k(C_G(Q) \times C_H(Q))$-module for any $p$-subgroup $Q$ of $P$ containing $Z$. 
  Together with Remark~\ref{remark : Brauer indec}, 
  we have that $M$ is Brauer indecomposable. 
  Thus, 
  by Proposition~\ref{fully normalized and construction}(ii), 
  we obtain an isomorphism 
  $$
  \Res_{C_G(Q) \times C_H(Q)}^{N_{G \times H}(\Delta Q)}(M(\Delta Q)) \cong \Sc(C_G(Q) \times C_H(Q), \Delta C_P(Q))
  $$
  of $k(C_G(Q) \times C_H(Q))$-modules for every fully normalized subgroup $Q$ of $P$ properly containing $Z$. 
  Combining this isomorphism with the fact proved above that $X(\Delta Q)$ induces a Morita equivalence between $B_0(C_G(Q))$ and $B_0(C_H(Q))$, 
  we conclude that $M(\Delta Q)$ also induces a Morita equivalence between $B_0(C_G(Q))$ and $B_0(C_H(Q))$ 
  for every fully normalized subgroup $Q$ of $P$ properly containing $Z$. 
  \par
  Consequently, 
  Theorem~\ref{Z-hariawase} implies that 
  $M$ induces a relatively $Z$-stable equivalence of Morita type between $B_0(G)$ and $B_0(H)$. 
\end{proof}

\section{Applications of Theorem~\ref{main1}}
In this section, 
we prove Theorems~\ref{main2} and~\ref{main3}. 
\par
First, 
we prove Theorem~\ref{main2}. 
For this purpose, 
we prepare the following lemma. 
\begin{lem} \label{Scott transpose}
  Let $G, G'$, and $H$ be finite groups 
  with a common Sylow $p$-subgroup $P$ such that 
  $\mathcal{F}_P(G) = \mathcal{F}_P(G') = \mathcal{F}_P(H)$. 
  Let $Z$ be a proper subgroup of $P$. 
  Let $M := \Sc(G \times G', \Delta P)$ and $N := \Sc(G' \times H, \Delta P)$. 
  Suppose that $M$ induces a relatively $Z$-stable equivalence of Morita type between $B_0(G)$ and $B_0(G')$, 
  and that $N$ induces a relatively $Z$-stable equivalence of Morita type between $B_0(G')$ and $B_0(H)$. 
  Then 
  $\Sc(G \times H, \Delta P)$ induces a relatively $Z$-stable equivalence of Morita type between $B_0(G)$ and $B_0(H)$. 
\end{lem}
\begin{proof}
  Set $A := B_0(G), B := B_0(G')$ and $C := B_0(H)$. 
  Since $M$ and $N$ induce relatively $Z$-stable equivalences of Morita type, 
  $M \otimes_B N$ induces a relatively $Z$-stable equivalence of Morita type between $A$ and $C$. 
  Moreover, 
  since $M$ is a direct summand of $\Ind_{\Delta P}^{G \times G'}(k_{\Delta P}) \cong kG \otimes_{kP} kG'$ 
  and $N$ is a direct summand of $\Ind_{\Delta P}^{G' \times H}(k_{\Delta P}) \cong kG' \otimes_{kP} kH$, 
  it follows that $M \otimes_B N$ is a direct summand of 
  $kG \otimes_{kP} kG' \otimes_{kG'} kG' \otimes_{kP} kH$. 
  Since 
  $kG \otimes_{kP} kG' \otimes_{kG'} kG'$ is a $\Delta P$-projective $p$-permutation $k(G \times G')$-module, 
  it is also a $\Delta P$-projective $p$-permutation $k(G \times P)$-module by~\cite[Lemma 4.3]{Ri96}. 
  Hence $kG \otimes_{kP} kG' \otimes_{kG'} kG'$ is a direct summand of $\Ind_{\Delta P}^{G \times P}(k_{\Delta P})$. 
  We note that 
  $kG \otimes_{kP} kG' \otimes_{kG'} kG' \otimes_{kP} kH \cong \Ind_{G \times P}^{G \times H}(kG \otimes_{kP} kG' \otimes_{kG'} kG')$ 
  as $k(G \times H)$-modules. 
  Thus $M \otimes_B N$ is a direct summand of $\Ind_{G \times P}^{G \times H}(\Ind_{\Delta P}^{G \times P}(k_{\Delta P})) \cong \Ind_{\Delta P}^{G \times H}(k_{\Delta P})$, 
  which implies that $M \otimes_B N$ is a $\Delta P$-projective $p$-permutation $k(G \times H)$-module. 
  \par
  We show that $\Sc(G \times H, \Delta P)$ induces a relatively $Z$-stable equivalence of Morita type between $A$ and $C$. 
  By~\cite[Lemma 3.3]{kla}, 
  $k_G$ is a direct summand of $M \otimes_B k_{G'}$, 
  and $k_{G'}$ is a direct summand of $N \otimes_C k_H$. 
  Hence $k_G$ is a direct summand of $(M \otimes_B N) \otimes_C k_H$. 
  Again, 
  \cite[Lemma 3.3]{kla} implies that the Scott module $\Sc(G \times H, \Delta P)$ is a direct summand of $M \otimes_B N$. 
  Since $M \otimes_B N$ induces a relatively $Z$-stable equivalence of Morita type between $A$ and $C$, 
  ~\cite[Theorem 1.2(i)]{KN} shows that $\Sc(G \times H, \Delta P)$ is, 
  up to isomorphism, 
  the unique indecomposable non-$\Delta Z$-projective direct summand of $M \otimes_B N$. 
  Consequently, 
  $\Sc(G \times H, \Delta P)$ induces a relatively $Z$-stable equivalence of Morita type between $A$ and $C$. 
\end{proof}
We now assume that $p = 2$ 
and consider finite groups with generalized quaternion Sylow $2$-subgroups $P \cong Q_{2^n}$, 
where $n \geq 3$. 
Suppose first that $n = 3$. 
Then $P/Z(P) \cong C_2 \times C_2$. 
By the classification of principal blocks with Klein four defect groups in~\cite[Theorem 1.1]{CEL}, 
every such principal block is splendidly Morita equivalent to one of 
$B_0(C_2 \times C_2), B_0(A_4)$ and $B_0(A_5)$. 
Moreover, 
$B_0(A_4)$ and $B_0(A_5)$ are splendidly stably equivalent of Morita type. 
Thus, 
the splendid stable equivalences required in this case are determined by the fusion system on $C_2 \times C_2$. 
Suppose next that $n \geq 4$. 
Then $P/Z(P)$ is a dihedral group of order at least $8$, 
and ~\cite[Proposition 4.6]{kla} applies. 
Combining these results with Theorem~\ref{main1}, 
we obtain Theorem~\ref{main2}.  
\begin{proof}[Proof of Theorem~\ref{main2}]
  Set $Z := Z(P)$ and $\overline{P} := P/Z$. 
  Write $G' := G/O_{2'}(G)$ and $H' := H/O_{2'}(H)$. 
  We identify $Z$ with its images in $G'$ and $H'$. 
  Then it is well known that the Scott module 
  $\Sc(G \times G', \Delta P)$ induces a Morita equivalence between $B_0(G)$ and $B_0(G')$, 
  and $\Sc(H \times H', \Delta P)$ induces a Morita equivalence between $B_0(H)$ and $B_0(H')$. 
  Moreover, 
  we have $\mathcal{F}_P(G') = \mathcal{F}_P(G) = \mathcal{F}_P(H) = \mathcal{F}_P(H')$. 
  Hence, 
  by Lemma~\ref{Scott transpose}, 
  it suffices to show that $\Sc(G' \times H', \Delta P)$ induces a relatively $Z$-stable equivalence of Morita type between $B_0(G')$ and $B_0(H')$. 
  Clearly, 
  we have $O_{2'}(G') = O_{2'}(H') = \{1\}$, 
  and by the Brauer--Suzuki theorem, 
  $Z = Z(G') = Z(H')$. 
  Thus we have $\mathcal{F}_{\overline{P}}(\overline{G}') = \mathcal{F}_{\overline{P}}(\overline{H}')$, 
  where $\overline{G}' := G'/Z$ and $\overline{H}' := H'/Z$.  
  Therefore, 
  by Theorem~\ref{main1}, 
  it suffices to show that $\Sc(\overline{G}' \times \overline{H}', \Delta\overline{P})$ induces a stable equivalence of Morita type between $B_0(\overline{G}')$ and $B_0(\overline{H}')$. 
  \par
  Suppose first that $n = 3$. 
  Then $\overline{P} \cong C_2 \times C_2$. 
  By~\cite[Theorem 2.1]{klb} (see also~\cite[Theorem 1.1]{CEL}), 
  $B_0(\overline{G}')$ and $B_0(\overline{H}')$ are splendidly Morita equivalent to one of $B_0(\overline{P})$, 
  $B_0(A_4)$, 
  and $B_0(A_5)$, 
  and these Morita equivalences are induced by the corresponding Scott modules. 
  Moreover, 
  by~\cite[Theorem 5.3]{CG}, 
  $\mathcal{F}_{\overline{P}}(\overline{P}) \neq \mathcal{F}_{\overline{P}}(A_4) = \mathcal{F}_{\overline{P}}(A_5)$. 
  Suppose first that $B_0(\overline{G}')$ is splendidly Morita equivalent to $B_0(\overline{P})$. 
  Then $\mathcal{F}_{\overline{P}}(\overline{G}') = \mathcal{F}_{\overline{P}}(\overline{P})$ since splendid Morita equivalences preserve the fusion systems. 
  Since $\mathcal{F}_{\overline{P}}(\overline{G}') = \mathcal{F}_{\overline{P}}(\overline{H}')$, 
  it follows that $B_0(\overline{H}')$ is also splendidly Morita equivalent to $B_0(\overline{P})$. 
  Hence, 
  by Lemma~\ref{Scott transpose}, 
  the Scott module $\Sc(\overline{G}' \times \overline{H}', \Delta \overline{P})$ induces a Morita equivalence between $B_0(\overline{G}')$ and $B_0(\overline{H}')$. 
  Thus, 
  we may assume that $B_0(\overline{G}')$ is splendidly Morita equivalent to $B_0(A_4)$ or $B_0(A_5)$. 
  Since $\mathcal{F}_{\overline{P}}(A_4) = \mathcal{F}_{\overline{P}}(A_5)$, 
  the block $B_0(\overline{H}')$ is splendidly Morita equivalent to either $B_0(A_4)$ or $B_0(A_5)$. 
  If $B_0(\overline{G}')$ and $B_0(\overline{H}')$ are both splendidly Morita equivalent to $B_0(A_4)$, 
  or both splendidly Morita equivalent to $B_0(A_5)$, 
  then Lemma~\ref{Scott transpose} implies that $\Sc(\overline{G}' \times \overline{H}', \Delta \overline{P})$ induces a Morita equivalence between $B_0(\overline{G}')$ and $B_0(\overline{H}')$. 
  Finally, 
  suppose that $B_0(\overline{G}')$ is splendidly Morita equivalent to $B_0(A_4)$ and $B_0(\overline{H}')$ is splendidly Morita equivalent to $B_0(A_5)$. 
  Since $A_5$ has a trivial-intersection Sylow $2$-subgroup $\overline{P}$ and $N_{A_5}(\overline{P}) \cong A_4$, 
  the Scott module $\Sc(A_4 \times A_5, \Delta \overline{P})$ induces a stable equivalence of Morita type between $B_0(A_4)$ and $B_0(A_5)$. 
  Applying Lemma~\ref{Scott transpose} twice, 
  we conclude that $\Sc(\overline{G}' \times \overline{H}', \Delta \overline{P})$ induces a stable equivalence of Morita type between $B_0(\overline{G}')$ and $B_0(\overline{H}')$. 
  The case where $B_0(\overline{G}')$ is splendidly Morita equivalent to $B_0(A_5)$ and $B_0(\overline{H}')$ is splendidly Morita equivalent to $B_0(A_4)$ can be proved in the same way. 
  \par
  It remains to consider the case $n \geq 4$. 
  Then $\overline{P}$ is a dihedral group $D_{2^{n-1}}$ of order $2^{n-1} \geq 8$. 
  Since $O_{2'}(\overline{G}') = O_{2'}(\overline{H}') = \{1\}$ and $\mathcal{F}_{\overline{P}}(\overline{G}') = \mathcal{F}_{\overline{P}}(\overline{H}')$, 
  \cite[Proposition 4.6]{kla} implies that 
  the Scott module $\Sc(\overline{G}' \times \overline{H}', \Delta \overline{P})$ induces a stable equivalence of Morita type between $B_0(\overline{G}')$ and $B_0(\overline{H}')$. 
  \par
  Hence, 
  in all cases, 
  the Scott module $\Sc(\overline{G}' \times \overline{H}', \Delta \overline{P})$ induces a stable equivalence of Morita type between $B_0(\overline{G}')$ and $B_0(\overline{H}')$. 
\end{proof}
We next prove Theorem~\ref{main3}. 
We begin with a general observation, 
valid for an arbitrary prime $p$, 
that will be used in the proof. 
Let $G$ and $H$ be finite groups with a common Sylow $p$-subgroup $P$ such that $\mathcal{F}_P(G) = \mathcal{F}_P(H)$. 
Set $Z := Z(P)$ and $M := \Sc(G \times H, \Delta P)$. 
We note that, 
in the proof of the implication (ii) $\Rightarrow$ (i) of~\cite[Theorem 1.1]{KN}, 
the assumption $Z \leq Z(G) \cap Z(H)$ is not used. 
Consequently, 
if $M$ induces a relatively $Z$-stable equivalence of Morita type between $B_0(G)$ and $B_0(H)$, 
then $M(\Delta Q)$ induces a Morita equivalence between $B_0(C_G(Q))$ and $B_0(C_H(Q))$ for every subgroup $Q$ of $P$ such that $Z \lneq Q$. 
\begin{proof}[Proof of Theorem~\ref{main3}]
  Set $Z := Z(P)$ and $M := \Sc(G \times H, \Delta P)$. 
  By~\cite[Theorem 1.3]{IK}, 
  to prove that $M$ is Brauer indecomposable, 
  it suffices 
  to show that, 
  for every fully normalized subgroup $Q$ of $P$, 
  the $k(C_G(Q) \times C_H(Q))$-module 
  $
  \Res_{C_G(Q) \times C_H(Q)}^{N_{G \times H}(\Delta Q)}(\Sc(N_{G \times H}(\Delta Q), \Delta N_P(Q)))
  $ 
  is indecomposable. 
  Let $Q$ be a fully normalized subgroup of $P$. 
  \par
  The case $Q = \{1\}$ is clear. 
  Hence we may assume that $Q \neq \{1\}$. 
  We note that $Z$ is fully normalized. 
  Indeed, 
  since $Z = Z(P)$ is a normal subgroup of $P$, 
  we have $N_P(Z) = P$. 
  Hence $N_P(Z)$ is a Sylow $2$-subgroup of both $N_G(Z)$ and $N_H(Z)$. 
  Thus, 
  by Proposition~\ref{tokutyou normalized}, 
  $Z$ is fully normalized. 
  Suppose first that $Z \lneq Q$. 
  By Theorem~\ref{main2}, 
  the Scott module $\Sc(G \times H, \Delta P)$ induces a relatively $Z$-stable equivalence of Morita type between $B_0(G)$ and $B_0(H)$. 
  Then, 
  $M(\Delta Q)$ induces a Morita equivalence between $B_0(C_G(Q))$ and $B_0(C_H(Q))$. 
  Hence $\Res_{C_G(Q) \times C_H(Q)}^{N_{G \times H}(\Delta Q)}(M(\Delta Q))$ is indecomposable. 
  It follows from~Proposition~\ref{fully normalized and construction}(i) that 
  $\Res_{C_G(Q) \times C_H(Q)}^{N_{G \times H}(\Delta Q)}(\Sc(N_{G \times H}(\Delta Q), \Delta N_P(Q)))$ is isomorphic to a direct summand of $\Res_{C_G(Q) \times C_H(Q)}^{N_{G \times H}(\Delta Q)}(M(\Delta Q))$. 
  Therefore, 
  $
  \Res_{C_G(Q) \times C_H(Q)}^{N_{G \times H}(\Delta Q)}(\Sc(N_{G \times H}(\Delta Q), \Delta N_P(Q)))
  $ 
  is indecomposable. 
  \par
  It remains to consider the case $Q = Z$. 
  Since $Z$ is isomorphic to $C_2$, 
  we have $\Aut(Z) = \{1\}$, 
  which implies that $N_{G \times H}(\Delta Z) = C_{G \times H}(\Delta Z) = C_G(Z) \times C_H(Z)$. 
  Thus, 
  in this case, 
  $$
  \Res_{C_G(Z) \times C_H(Z)}^{N_{G \times H}(\Delta Z)}(\Sc(N_{G \times H}(\Delta Z), \Delta N_P(Z))) = \Sc(N_{G \times H}(\Delta Z), \Delta N_P(Z))
  $$ 
  is indecomposable. 
  Hence, 
  $\Res_{C_G(Q) \times C_H(Q)}^{N_{G \times H}(\Delta Q)}(\Sc(N_{G \times H}(\Delta Q), \Delta N_P(Q)))$ is indecomposable for every fully normalized subgroup $Q$ of $P$. 
  Therefore, 
  \cite[Theorem 1.3]{IK} implies that the Scott module $M = \Sc(G \times H, \Delta P)$ is Brauer indecomposable. 
\end{proof}
\begin{re} \label{ KL quater lemma 2.2 tono hikaku remark}
  Let $G$ and $H$ be finite groups with a common Sylow $2$-subgroup $P \cong Q_{2^n}$, 
  where $n \geq 3$. 
  In this setting, 
  the Brauer indecomposability of $\Sc(G \times H, \Delta P)$ is also considered in~\cite[Lemma 2.2]{klb}. 
  However, 
  that lemma does not determine whether, 
  for example, 
  $\Sc(\SL(2,7) \times \SL(2,9), \Delta Q_{16})$ is Brauer indecomposable, 
  since $B_0(\SL(2,7))$ and $B_0(\SL(2,9))$ are not splendidly Morita equivalent. 
  On the other hand, 
  these two groups have the same fusion system on $Q_{16}$. 
  It therefore follows from Theorem~\ref{main3} that 
  $\Sc(\SL(2,7) \times \SL(2,9), \Delta Q_{16})$ is Brauer indecomposable. 
\end{re}
Combining Theorem~\ref{main2} with the classification of saturated fusion systems on generalized quaternion groups in~\cite[Theorem 5.3]{CG}, 
we obtain the following explicit description of the pairs of principal blocks that are relatively $Z(P)$-stably equivalent of Morita type. 
\begin{eg} \label{class Z-stable cor}
  Let $G$ and $H$ be finite groups with a common Sylow $2$-subgroup $P \cong Q_{2^n}$, 
  where $n \geq 3$, 
  and let $M := \Sc(G \times H, \Delta P)$. 
  \begin{enumerate}[label=(\roman*)]
    \item If $G = \SL(2,q)$ and $H = \SL(2,q')$, 
    where $q$ and $q'$ are odd prime powers such that $|G|_2 = |H|_2 \geq 8$, 
    then $M$ induces a relatively $Z(P)$-stable equivalence of Morita type between $B_0(G)$ and $B_0(H)$. 
    Moreover, 
    when $n = 4$, 
    the same conclusion holds if $G = 2.A_7$ and $H = \SL(2,q)$, 
    where $q$ is an odd prime power satisfying $|\SL(2,q)|_2 = 16$. 
    \item If $G = 2.\PGL(2,q)$ and $H = 2.\PGL(2,q')$, 
    where $q$ and $q'$ are odd prime powers such that $|G|_2 = |H|_2$, 
    then $M$ induces a relatively $Z(P)$-stable equivalence of Morita type between $B_0(G)$ and $B_0(H)$. 
  \end{enumerate}
\end{eg}
\section*{Acknowledgements}
The author is grateful to Naoko Kunugi for her valuable advice and helpful suggestions, 
and to Kyoichi Suzuki and Shuji Fujino for their helpful comments. 
The author also thanks the anonymous referee for a careful reading of the manuscript and for detailed comments that substantially improved its organization and presentation.

\end{document}